\documentclass[11pt,reqno,letterpaper]{amsart}
\usepackage{amsmath,amssymb,amsthm,mathtools,mathrsfs}
\usepackage{aliascnt,microtype,enumitem}
\usepackage[colorlinks=true,linkcolor=blue,citecolor=blue,urlcolor=blue]{hyperref}
\usepackage[nameinlink,noabbrev]{cleveref}
\hypersetup{pdftitle={Stability for Critical Points of the Hardy--Littlewood--Sobolev Inequality: The Multi-Bubble Case},pdfauthor={Anonymous Authors},pdfkeywords={Hardy--Littlewood--Sobolev inequality, critical points, multi-bubble stability, non-Hilbertian distance}}
\allowdisplaybreaks
\numberwithin{equation}{section}
\newtheorem{theorem}{Theorem}[section]
\newcommand{\sharedtheorem}[2]{\newaliascnt{#1}{theorem}\newtheorem{#1}[#1]{#2}\aliascntresetthe{#1}}
\sharedtheorem{proposition}{Proposition}
\sharedtheorem{lemma}{Lemma}
\sharedtheorem{corollary}{Corollary}
\sharedtheorem{claim}{Claim}
\theoremstyle{definition}\sharedtheorem{definition}{Definition}
\theoremstyle{remark}\sharedtheorem{remark}{Remark}
\newcommand{\R}{\mathbb R}
\newcommand{\N}{\mathbb N}

\newcommand{\norm}[1]{\left\lVert #1\right\rVert}

\newcommand{\ip}[2]{\left\langle #1,#2\right\rangle}
\newcommand{\dd}{\,\mathrm d}
\newcommand{\Mcal}{\mathcal M}
\newcommand{\GamS}{\Gamma}
\newcommand{\OmH}{\omega_H}
\newcommand{\OmS}{\omega_S}
\newcommand{\Qint}{\mathscr Q}
\title[HLS critical-point stability: the multi-bubble case]{Stability for Critical Points of the Hardy--Littlewood--Sobolev Inequality:\\ The Multi-Bubble Case}

\author{Bohan Wang}
\address[Bohan Wang]{Key Laboratory of Algebraic Lie Theory and Analysis of Ministry of Education, School of Mathematics and Statistics, Beijing Institute of Technology, Beijing
100081, PR China}
\email{wangbohanbit2022@163.com}

\date{}
\begin{document}
\begin{abstract}
Let $0<s<\frac{n}{2}$, $p=\frac{2n}{n+2s}$, and $\nu\ge2$.
For nonnegative function
$f\in L^p(\R^n)$  satisfies
\[
 (\nu-\eta)\mathcal S_{s,n}^{\frac{n}{2s}}
 \le \int_{\R^n} f^p\,dx
 \le (\nu+\eta)\mathcal S_{s,n}^{\frac{n}{2s}}
\]
for a fixed $0<\eta<\frac{1}{2}$, we estimate 
the $L^p$ distance $d(f,\Mcal_{\mathrm{HLS}}^{(\nu)})$
to sums of $\nu$ bubbles.
  Set
\[
 t=\bigl\|f^{p-1}-(-\Delta)^{-s}f\bigr\|_{L^{\frac{2n}{n-2s}}}.
\]
For sufficiently small $t>0$, we prove
\[
 d(f,\Mcal_{\mathrm{HLS}}^{(\nu)})\le C
 \begin{cases}
 t, & n<6s,\\
 t\bigl(1+\log\frac{1}{t}\bigr)^{\frac{2}{3}}, & n=6s,\\
 t^{\frac{n+2s}{2(n-2s)}}, & n>6s .
 \end{cases}
\]
\end{abstract}
\maketitle
\section{Introduction}

Let $0<s<\frac{n}{2}$. Lieb's sharp Hardy--Littlewood--Sobolev (HLS) inequality in the conformal case \cite{Lieb} states that
\begin{equation*}
 \norm f_{L^{\frac{2n}{n+2s}}(\R^n)}^2
 \ge \mathcal S_{s,n}\norm{(-\Delta)^{-\frac{s}{2}}f}_{L^2(\R^n)}^2.
\end{equation*}
After multiplying $f$ by  Lagrange multiplier $\lambda^{-\frac{1}{2-p}}$, we  write  Euler–Lagrange equation as
\begin{equation}\label{eq:HLS-eq}
 (-\Delta)^{-s}f=|f|^{-\frac{4s}{n+2s}}f.
\end{equation}
By \cite{ChenLiOu,LiMovingSpheres}, every positive solution
$f\in L^p(\R^n)$ of \eqref{eq:HLS-eq} has the form
\begin{equation}\label{eq:H-bubble}
 U_H(z,\lambda)(x)=c_{n,s}\left(\frac{\lambda}{1+\lambda^2|x-z|^2}\right)^{\frac{n+2s}{2}},
 \quad z\in\R^n,\quad\lambda>0,
\end{equation}
where
\[
 c_{n,s}=2^{\frac{n+2s}{2}}\left(\frac{\Gamma(\frac n2+s)}{\Gamma(\frac n2-s)}\right)^{\frac{n+2s}{4s}}.
\]
Let $\nu\ge 2$ be an integer and  $f\in L^p(\R^n)$ be nonnegative function.
When $\int_{\R^n} f^p\,dx$ is close to
$\nu\mathcal S_{s,n}^{\frac{n}{2s}}$, we estimate the $L^p$ distance
from $f$ to sums of $\nu$ bubbles in terms of
$\bigl\|f^{p-1}-(-\Delta)^{-s}f\bigr\|_{L^{\frac{2n}{n-2s}}}$.

We use the unitary Fourier transform
\[
 \widehat u(\xi)=(2\pi)^{-\frac{n}{2}}\int_{\R^n}e^{-ix\cdot\xi}u(x)\dd x
\]
and define
\[
 \widehat{(-\Delta)^su}(\xi)=|\xi|^{2s}\widehat u(\xi).
\]
Thus
\begin{equation}\label{eq:Riesz-kernel}
 (-\Delta)^{-s}g=\Phi_{n,s}*g,\qquad \Phi_{n,s}(x)=\kappa_{n,s}|x|^{2s-n},\qquad
 \kappa_{n,s}=\frac{\Gamma(\frac n2-s)}{2^{2s}\pi^{\frac{n}{2}}\Gamma(s)}.
\end{equation}
The dual fractional Sobolev inequality is
\begin{equation}\label{eq:Sobolev}
 \norm u_{\dot H^s(\R^n)}^2\ge\mathcal S_{s,n}\norm u_{L^{\frac{2n}{n-2s}}(\R^n)}^2,
\end{equation}
and its normalized critical equation is
\begin{equation}\label{eq:S-eq}
 (-\Delta)^su=|u|^{\frac{4s}{n-2s}}u.
\end{equation}
By the classification of positive solutions of  \cite{ChenLiOu,LiMovingSpheres}, every positive
$u\in\dot H^s(\R^n)$ satisfying \eqref{eq:S-eq} has the form
\begin{equation}\label{eq:U-bubble}
 U[z,\lambda](x)=\alpha_{n,s}\left(\frac{\lambda}{1+\lambda^2|x-z|^2}\right)^{\frac{n-2s}{2}},
\end{equation}
where
\[ \alpha_{n,s}=2^{\frac{n-2s}{2}}\left(\frac{\Gamma(\frac n2+s)}{\Gamma(\frac n2-s)}\right)^{\frac{n-2s}{4s}}.\]
Throughout the paper, define
\begin{equation*}
\begin{aligned}
 p&=\frac{2n}{n+2s},&q&=\frac{2n}{n-2s},\\
 \gamma&=p-1=\frac{n-2s}{n+2s},&m&=\gamma^{-1}=\frac{n+2s}{n-2s}.
\end{aligned}
\end{equation*} 
Then $p'=q$, $mp=q$, and $\gamma q=p$. Since $U[z,\lambda]$ solves
\eqref{eq:S-eq} and $\alpha_{n,s}^m=c_{n,s}$,
\begin{equation}\label{eq:bubble-duality}
 U_H(z,\lambda)=U[z,\lambda]^m,\qquad
 (-\Delta)^{-s}U_H(z,\lambda)=U[z,\lambda].
\end{equation}
Moreover, for all $z\in\R^n$ and $\lambda>0$,
\begin{equation*}
 \int_{\R^n}U_H(0,1)^p\dd x=\int_{\R^n}U[0,1]^q\dd x
 =\mathcal S_{s,n}^{\frac n{2s}}.
\end{equation*}
For $a>0$ we set $|t|^{a-1}t=0$ at $t=0$. The maps $t\mapsto |t|^{m-1}t$ and $t\mapsto |t|^{p-2}t$ are inverses. For $f\in L^p(\R^n)$ and $u\in\dot H^s(\R^n)$, write
\begin{equation}\label{eq:t-Gamma}
 t=\norm{|f|^{p-2}f-(-\Delta)^{-s}f}_{L^q},\qquad
 \GamS(u)=\norm{(-\Delta)^su-|u|^{m-1}u}_{\dot H^{-s}}.
\end{equation}
Bianchi and Egnell \cite{BianchiEgnell} proved that the deficit in the
Sobolev inequality controls the squared distance to the set of
optimizers. Chen, Frank and Weth \cite{ChenFrankWeth} extended the
estimate to the fractional Sobolev inequality \eqref{eq:Sobolev}:
\[
 \norm u_{\dot H^s}^2-\mathcal S_{s,n}\norm u_{L^q}^2
 \ge c_{n,s}\inf_{c\in\R,\ z\in\R^n,\ \lambda>0}
 \norm{u-cU[z,\lambda]}_{\dot H^s}^2 .
\]
Chen, Lu and Tang obtained further stability estimates for the HLS
and fractional Sobolev inequalities, including explicit and
dimension-dependent bounds
\cite{ChenLuTangExplicit,ChenLuTangAsymptotic,ChenLuTangHLS}.

For the critical equation \eqref{eq:S-eq}, we consider functions $u$
with small $\GamS(u)$. The aim is to estimate the distance from $u$ to sums of the bubbles
$U[z_i,\lambda_i]$ in \eqref{eq:U-bubble}. The compactness results of Struwe
\cite{Struwe}, Gérard \cite{Gerard} and Palatucci and Pisante
\cite{PalatucciPisante} give a qualitative description of concentration.
Figalli and Glaudo \cite{FigalliGlaudo} and Deng, Sun and Wei
\cite{DengSunWei} obtained quantitative estimates for the distance
to a sum of bubbles in the classical case. Chen, Kim and Wei
\cite{ChenKimWei} obtained such estimates for fractional orders.
For the HLS equation \eqref{eq:HLS-eq},
Chen, Lu and Tang \cite{ChenLuTangSingle} showed that
if $f\in L^p(\R^n)$ is a real-valued function and
\[
 \frac{1}{2}\mathcal S_{s,n}^{\frac{n}{2s}}
 \le \int_{\R^n}|f|^p\,\dd x
 \le \frac{3}{2}\mathcal S_{s,n}^{\frac{n}{2s}},
\]
then
\[
 \inf_{\substack{z\in\R^n,\ \lambda>0\\ \varepsilon\in\{-1,1\}}}
 \norm{f-\varepsilon U_H(z,\lambda)}_{L^p}\le Ct.
\]
In this paper, $\nu\ge2$ is an integer and $f\in L^p(\R^n)$ is
nonnegative function and satisfies
\[
 \Bigl|\int_{\R^n}f^p\,\dd x-\nu\mathcal S_{s,n}^{\frac{n}{2s}}\Bigr|
 \le\eta\,\mathcal S_{s,n}^{\frac{n}{2s}}
\]
for a fixed $0<\eta<\frac12$. Our aim is to estimate the order of the $L^p$ distance from $f$ to
sums of $\nu$ bubbles $U_H(z_i,\lambda_i)$ as $t\to0$.
\medskip

For $\nu\in\N$, 
 let
\begin{equation*}
\begin{aligned}
 \Mcal_{\mathrm{HLS}}^{(\nu)}&=\left\{\sum_{i=1}^{\nu}U_H(z_i,\lambda_i):z_i\in\R^n,\ \lambda_i>0\right\},\\
 \Mcal_s^{(\nu)}&=\left\{\sum_{i=1}^{\nu}U[z_i,\lambda_i]:z_i\in\R^n,\ \lambda_i>0\right\},
\end{aligned}
\end{equation*}
and define
\begin{equation}\label{eq:distances}
d(f,\Mcal_{\mathrm{HLS}}^{(\nu)})=\inf_{W\in\Mcal_{\mathrm{HLS}}^{(\nu)}}\norm{f-W}_{L^p},\qquad
 d(u,\Mcal_s^{(\nu)})=\inf_{V\in\Mcal_s^{(\nu)}}\norm{u-V}_{\dot H^s}.
\end{equation}
For $\varepsilon\in\{-1,1\}$, it follows that
\begin{equation*}
 d(\varepsilon f,\Mcal_{\mathrm{HLS}}^{(\nu)})
 =\inf_{W\in\Mcal_{\mathrm{HLS}}^{(\nu)}}\norm{f-\varepsilon W}_{L^p}.
\end{equation*}
The parameter pairs $(z_i,\lambda_i)$ need not be distinct
in \eqref{eq:distances}.
For $\nu\ge2$, following  \cite{ChenKimWei}, let
\begin{equation}\label{eq:qij}
 q_{ij}=\left(\frac{\lambda_i}{\lambda_j}+\frac{\lambda_j}{\lambda_i}
 +\lambda_i\lambda_j|z_i-z_j|^2\right)^{-\frac{n-2s}{2}},
 \qquad \Qint=\max_{i\ne j}q_{ij},
\end{equation}
where $\Qint=0$ for $\nu=1$. 
A family of bubbles is $\delta$-interacting if $\Qint\le\delta$.
For $0<t\le1$, define
\begin{equation*}
 \OmH(t)=
 \begin{cases}
 t, & n<6s,\\
 t\left(1+\log\frac{1}{t}\right)^{\frac{2}{3}}, & n=6s,\\
 t^{\frac{m}{2}}, & n>6s.
 \end{cases}
\end{equation*}
Let $\OmH(0)=0$ and extend $\OmH$ to $[0,\infty)$
as a nondecreasing function.
\medskip

The following theorem gives the global $L^p$ distance estimate for
nonnegative functions in terms of $t$ defined in \eqref{eq:t-Gamma}.

\begin{theorem}\label{thm:global-HLS}
Let $0<s<\frac{n}{2}$, $\nu\ge2$, and $0<\eta<\frac{1}{2}$. 
Suppose that $f\in L^p(\R^n)$ is nonnegative function and
\begin{equation}\label{eq:energy-window-HLS}
 (\nu-\eta)\mathcal S_{s,n}^{\frac{n}{2s}}
 \le \int_{\R^n}f^p\,\dd x
 \le (\nu+\eta)\mathcal S_{s,n}^{\frac{n}{2s}}.
\end{equation}
Then there exists a constant $C=C(n,s,\nu,\eta)>0$ such that
\begin{equation}\label{eq:global-estimate}
 d(f,\Mcal_{\mathrm{HLS}}^{(\nu)})\le C\OmH(t).
\end{equation}
Moreover, if $t$ is sufficiently small, there are bubbles
$U_{H,i}=U_H(z_i,\lambda_i)$ such that the remainder
\[
 r=f-\sum_{i=1}^{\nu}U_{H,i}
\]
satisfies
\begin{equation*}
 \norm{r}_{L^p}\le C\OmH(t),\qquad \Qint\le Ct,
\end{equation*}
and
\begin{equation}\label{eq:global-orthogonality}
 \ip{r}{Z_i^a}=0,\qquad i=1,\ldots,\nu,\quad a=1,\ldots,n+1.
\end{equation}
Here $\Qint$ is given by \eqref{eq:qij} for the parameters
$(z_i,\lambda_i)$. The functions $Z_i^a$ are the normalized
translation and dilation derivatives of $U[z_i,\lambda_i]$
defined in \eqref{eq:tangents}, and
$\ip{r}{Z_i^a}=\int_{\R^n}r Z_i^a\,\dd x$.
\end{theorem}

We outline the proof of \cref{thm:global-HLS}. Let $f_k\ge0$ satisfy
\eqref{eq:energy-window-HLS}, let $t_k$ be the quantity
\eqref{eq:t-Gamma} for $f_k$, and assume $t_k\to0$. 
Along a subsequence, there are $J\in\N$ and 
$(z_{i,k},\lambda_{i,k})$, $1\le i\le J$, such that
\[
 \Bigl\|f_k-\sum_{i=1}^{J}U_H(z_{i,k},\lambda_{i,k})\Bigr\|_{L^p}\to0,
 \qquad \Qint_k\to0.
\]
Then $\int_{\R^n}f_k^p\,\dd x\to J\mathcal S_{s,n}^{\frac{n}{2s}}$.
Since $0<\eta<\frac12$, \eqref{eq:energy-window-HLS} implies $J=\nu$,
see \cref{thm:HLS-compactness}. For small $t$, \cref{prop:uniform-entrance} gives
\eqref{eq:local-neighborhood} with $\varepsilon=1$. Hence
\cref{thm:local-HLS} yields
$d(f,\Mcal_{\mathrm{HLS}}^{(\nu)})\le C\OmH(t)$. For larger $t$,
\eqref{eq:energy-window-HLS} and the triangle inequality give
\[
 d(f,\Mcal_{\mathrm{HLS}}^{(\nu)})
 \le\bigl((\nu+\eta)\mathcal S_{s,n}^{\frac{n}{2s}}\bigr)^{\frac1p}
   +\nu\mathcal S_{s,n}^{\frac{n}{2sp}},
\]
and $\OmH(t)\ge c$ for a constant $c>0$. Thus
$d(f,\Mcal_{\mathrm{HLS}}^{(\nu)})\le C\OmH(t)$ after enlarging $C$.

The local  \cref{thm:local-HLS} applies to real-valued function $f$ close in $L^p$ to
$\varepsilon\sum\limits_iU_H(\widetilde z_i,\widetilde\lambda_i)$ with
$\varepsilon\in\{-1,1\}$. Set $v=(-\Delta)^{-s}(\varepsilon f)$. By
\eqref{eq:bubble-duality}, $v$ is close in $\dot H^s$ to
$\sum\limits_iU[\widetilde z_i,\widetilde\lambda_i]$, and
\cref{prop:transfer} gives $\GamS(v)\le Ct$. The estimate in \cite{ChenKimWei} yields 
$ \Bigl\|v-\sum_iU_i\Bigr\|_{\dot H^s}\le C\OmS(t)$.
To return to $\varepsilon f$, we bound the interaction term
\[
 \Bigl\|\Bigl(\sum_iU_i\Bigr)^m-\sum_iU_i^m\Bigr\|_{L^p}
 \le C\OmH(\Qint)
\]
in \cref{prop:interaction}. For $n=6s$, the interaction term contributes the factor
$(1+\log\frac{1}{t})^{\frac{2}{3}}$ in $\OmH(t)$. Hence
\[
 \Bigl\|\varepsilon f-\sum_iU_i^m\Bigr\|_{L^p}\le C\OmH(t).
\]
Finally, for $(z_i,\lambda_i)$,
$1\le i\le\nu$ and $r=f-\varepsilon\sum\limits_iU_H(z_i,\lambda_i)$,
\cref{thm:weak-strong} gives 
\[
 \ip{\varepsilon r}{Z_i^a}=0,\qquad \norm r_{L^p}\le C\OmH(t).
\]
\medskip

Section~\ref{sec:geometry} establishes $\GamS(v)\le Ct$ and proves
Theorem~\ref{thm:weak-strong}. In Section~\ref{sec:local-proof}, we
estimate the interactions between bubbles and prove
Theorem~\ref{thm:local-HLS}. 
The proof of Theorem~\ref{thm:global-HLS} is completed in
Section~\ref{sec:global-proof}.

\medskip

\noindent\textbf{AI disclosure.}
ChatGPT 6.2 Astra was used for proof exploration, literature search,
and editing help. The author verifies the correctness of all proofs
and takes full responsibility for the paper.

\section{Local approximation by sums of separated bubbles}\label{sec:geometry}
For $g\in L^p(\R^n)$, the $\dot H^{-s}$ norm is given by
\begin{equation}\label{eq:Hminus-def}
 \norm g_{\dot H^{-s}}^2
 =\ip{(-\Delta)^{-s}g}{g}
 =\norm{(-\Delta)^{-\frac{s}{2}}g}_{L^2}^2.
\end{equation}
The HLS inequality implies
\begin{equation}\label{eq:Hminus-embed}
 \norm g_{\dot H^{-s}}\le C_{n,s}\norm g_{L^p}.
\end{equation}
The completion of $L^p(\R^n)$ in the norm \eqref{eq:Hminus-def}
is $\dot H^{-s}(\R^n)$, the dual of $\dot H^s(\R^n)$.
With the Fourier norms, the map
\begin{equation}\label{eq:K-isometry}
 (-\Delta)^{-s}:\dot H^{-s}(\R^n)\longrightarrow\dot H^s(\R^n)
\end{equation}
is an isometric isomorphism.
\medskip

For $z\in\R^n$ and $\lambda>0$, define the translations and dilations
\begin{equation}\label{eq:critical-actions}
\begin{aligned}
 (\mathscr D^H_{z,\lambda}g)(x)
 &=\lambda^{\frac{n+2s}{2}}g(\lambda(x-z)),\\
 (\mathscr D^S_{z,\lambda}u)(x)
 &=\lambda^{\frac{n-2s}{2}}u(\lambda(x-z)).
\end{aligned}
\end{equation}
The following lemma records the effect of translations and dilations
on the norms and operators in \eqref{eq:t-Gamma}.
\begin{lemma}\label{lem:critical-actions}
For any $g\in L^p(\R^n)$ and $u\in\dot H^s(\R^n)$, there hold that
\begin{align*}
 \norm{\mathscr D^H_{z,\lambda}g}_{L^p}&=\norm g_{L^p},&
 \norm{\mathscr D^S_{z,\lambda}u}_{L^q}&=\norm u_{L^q}, \\
 \norm{\mathscr D^H_{z,\lambda}g}_{\dot H^{-s}}&=\norm g_{\dot H^{-s}},&
 \norm{\mathscr D^S_{z,\lambda}u}_{\dot H^s}&=\norm u_{\dot H^s}, \\
 (-\Delta)^{-s}\mathscr D^H_{z,\lambda}g&=\mathscr D^S_{z,\lambda}(-\Delta)^{-s}g,&
 |\mathscr D^H_{z,\lambda}g|^{p-2}(\mathscr D^H_{z,\lambda}g)&=\mathscr D^S_{z,\lambda}(|g|^{p-2}g), \\
 |\mathscr D^S_{z,\lambda}u|^{m-1}(\mathscr D^S_{z,\lambda}u)&=\mathscr D^H_{z,\lambda}(|u|^{m-1}u).
\end{align*}Consequently, $t$ is invariant under $\mathscr D^H_{z,\lambda}$,
and $\GamS$ is invariant under $\mathscr D^S_{z,\lambda}$.
\end{lemma}
\begin{proof}
By the change of variables $y=\lambda(x-z)$, we deduce that 
\[
 \norm{\mathscr D^H_{z,\lambda}g}_{L^p}=\norm g_{L^p},
 \qquad
 \norm{\mathscr D^S_{z,\lambda}u}_{L^q}=\norm u_{L^q}.
\]
Taking the Fourier transform gives
\[
 \widehat{\mathscr D^S_{z,\lambda}u}(\xi)
 =\lambda^{-\frac{n+2s}{2}}e^{-iz\cdot\xi}
  \widehat u\left(\frac{\xi}{\lambda}\right).
\]
Changing variables $\eta=\frac{\xi}{\lambda}$ in the Fourier norm, it is easy to get that 
\[
 \norm{\mathscr D^S_{z,\lambda}u}_{\dot H^s}=\norm u_{\dot H^s}.
\]
The Fourier multiplier $|\xi|^{-2s}$ implies
\[
 (-\Delta)^{-s}\mathscr D^H_{z,\lambda}
 =\mathscr D^S_{z,\lambda}(-\Delta)^{-s}.
\]
By \eqref{eq:K-isometry} and the $\dot H^s$ identity above,
\[
 \norm{\mathscr D^H_{z,\lambda}g}_{\dot H^{-s}}
 =\norm{\mathscr D^S_{z,\lambda}(-\Delta)^{-s}g}_{\dot H^s}
 =\norm{(-\Delta)^{-s}g}_{\dot H^s}
 =\norm g_{\dot H^{-s}}.
\]
Using $(p-1)(n+2s)=n-2s$ and $m(n-2s)=n+2s$, there holds
\[
\begin{aligned}
 |\mathscr D^H_{z,\lambda}g|^{p-2}\mathscr D^H_{z,\lambda}g
 &=\mathscr D^S_{z,\lambda}(|g|^{p-2}g),\\
 |\mathscr D^S_{z,\lambda}u|^{m-1}\mathscr D^S_{z,\lambda}u
 &=\mathscr D^H_{z,\lambda}(|u|^{m-1}u).
\end{aligned}
\]
Since $(-\Delta)^s$ is the inverse of $(-\Delta)^{-s}$, 
\[
 (-\Delta)^s\mathscr D^S_{z,\lambda}
 =\mathscr D^H_{z,\lambda}(-\Delta)^s.
\]
Thus the $L^q$ norm of $|g|^{p-2}g-(-\Delta)^{-s}g$ is invariant
under $g\mapsto\mathscr D^H_{z,\lambda}g$, and the $\dot H^{-s}$
norm of $(-\Delta)^su-|u|^{m-1}u$ is invariant under
$u\mapsto\mathscr D^S_{z,\lambda}u$.
\end{proof}

\begin{remark}\label{rem:no-amplitude-invariance}
The normalized HLS equation \eqref{eq:HLS-eq}  is invariant under the translations
and dilations $\mathscr D^H_{z,\lambda}$ in \eqref{eq:critical-actions}.
 For $f\in L^p(\R^n)$ and $a>0$,
\[
 |af|^{p-2}af-(-\Delta)^{-s}(af)
 =a^{p-1}|f|^{p-2}f-a(-\Delta)^{-s}f.
\]
If $f$ is a non-zero solution of \eqref{eq:HLS-eq}, then $af$ solves \eqref{eq:HLS-eq} if and only if $a^{p-1}=a$.
Since $1<p<2$ and $a>0$,
this is equivalent to $a=1$. 
\end{remark}

The following estimate is used to bound $\GamS(v)$ in terms of $t$.
\begin{lemma}\label{lem:power}
Let $m=q/p>1$. For all real-valued functions $v,w\in L^q(\R^n)$, we have
\begin{equation}\label{eq:power-Lp}
 \norm{|v|^{m-1}v-|w|^{m-1}w}_{L^p}
 \le C_m\bigl(\norm v_{L^q}^{m-1}+\norm w_{L^q}^{m-1}\bigr)
       \norm{v-w}_{L^q}.
\end{equation}
\end{lemma}
\begin{proof}
By the mean value theorem, for all $x,y\in\R$,
\begin{equation}\label{eq:power-pointwise}
 \bigl||x|^{m-1}x-|y|^{m-1}y\bigr|\le m|x-y|(|x|^{m-1}+|y|^{m-1}).
\end{equation}
Then H\"older's inequality yields \eqref{eq:power-Lp}, since
$\frac1p=\frac{m-1}{q}+\frac1q$.
\end{proof}

Next we  apply \eqref{eq:power-Lp} to $|f|^{p-2}f$ and $(-\Delta)^{-s}f$.

\begin{proposition}\label{prop:transfer}
Let $f\in L^p(\R^n)$ be real-valued function. For every $M>0$ there is a
constant $C=C(n,s,M)>0$ such that
\begin{equation}\label{eq:res-transfer}
 \GamS\bigl((-\Delta)^{-s}f\bigr)
 \le C\norm{|f|^{p-2}f-(-\Delta)^{-s}f}_{L^q}
\end{equation}
where $\norm f_{L^p}\le M$. Moreover,
\begin{equation}\label{eq:energy-transfer}
 \left|\norm{(-\Delta)^{-s}f}_{\dot H^s}^2
       -\int_{\R^n}|f|^p\,\dd x\right|
 \le \norm f_{L^p}\norm{|f|^{p-2}f-(-\Delta)^{-s}f}_{L^q}.
\end{equation}
If $f\ge0$, then $(-\Delta)^{-s}f\ge0$.
\end{proposition}

\begin{proof}
Since $m(p-1)=1$, applying \eqref{eq:Hminus-embed} and
\eqref{eq:power-Lp}, we obtain
\[
 \GamS\bigl((-\Delta)^{-s}f\bigr)
 \le C\bigl(\norm{|f|^{p-2}f}_{L^q}^{m-1}
           +\norm{(-\Delta)^{-s}f}_{L^q}^{m-1}\bigr)
       \norm{|f|^{p-2}f-(-\Delta)^{-s}f}_{L^q}.
\]
Observing that $\norm{|f|^{p-2}f}_{L^q}=\norm f_{L^p}^{p-1}$ and  $\norm{(-\Delta)^{-s}f}_{L^q}\le C_{n,s}\norm f_{L^p}$, it is easy to deduce that
 \eqref{eq:res-transfer} for $\norm f_{L^p}\le M$.
By \eqref{eq:K-isometry},
\[
 \norm{(-\Delta)^{-s}f}_{\dot H^s}^2-\int_{\R^n}|f|^p\,\dd x
 =\int_{\R^n}f\bigl((-\Delta)^{-s}f-|f|^{p-2}f\bigr)\,\dd x.
\]
H\"older's inequality implies \eqref{eq:energy-transfer}.
If $f\ge0$, then $(-\Delta)^{-s}f\ge0$ by \eqref{eq:Riesz-kernel}.
\end{proof}

 Fix $z_i^0\in\R^n$ and $\lambda_i^0>0$ for $i=1,\ldots,\nu$.
 For a real-valued function
$f\in L^p(\R^n)$ and a radius $r_0>0$, consider the minimum of
$\bigl\|f-\sum_{i=1}^{\nu}U_H(z_i,\lambda_i)\bigr\|_{\dot H^{-s}}$
over all choices of $z_i\in\R^n$ and $\lambda_i>0$,
$i=1,\ldots,\nu$, satisfying
\[
 \sum_{i=1}^{\nu}
 \left[
   \left(\log\frac{\lambda_i}{\lambda_i^0}\right)^2
   +(\lambda_i^0)^2|z_i-z_i^0|^2
 \right]<r_0^2.
\]
If the minimum is attained, write
$\sigma_H=\sum_{i=1}^{\nu}U_H(z_i,\lambda_i)$ for the minimizing sum
and $r=f-\sigma_H$ for its remainder.
\begin{theorem}\label{thm:weak-strong}
Fix $\nu\in\N$. There exist $\delta_0,r_0,\rho_0,C>0$, depending only on $n,s,\nu$, with the following property. 
Suppose that $\{U_H(z_i^0,\lambda_i^0)\}_{i=1}^{\nu}$
is $\delta_0$-interacting and  
\begin{equation}\label{eq:weak-local-hyp}
 \left\|f-\sum_{i=1}^{\nu}U_H(z_i^0,\lambda_i^0)\right\|_{L^p}\le\rho_0.
\end{equation}
The minimization problem has a unique solution
$(z_i,\lambda_i)_{i=1}^{\nu}$ in the ball of radius $r_0$.
 $r=f-\sigma_H$ satisfies
\begin{equation}\label{eq:orthogonality-main}
 \ip{r}{Z_i^a}=0,\qquad i=1,\ldots,\nu,\quad a=1,\ldots,n+1,
\end{equation}
where $Z_i^a$ is defined by \eqref{eq:tangents} at $(z_i,\lambda_i)$.
 Moreover,
\begin{equation}\label{eq:distance-comparison-main}
 d(f,\Mcal_{\mathrm{HLS}}^{(\nu)})\le\norm{r}_{L^p}\le C d(f,\Mcal_{\mathrm{HLS}}^{(\nu)}).
\end{equation}
\end{theorem}
\medskip

Let $U_1=U[z_1,\lambda_1]$ and $U_2=U[z_2,\lambda_2]$ be two
bubbles. Write
\begin{equation*}
\ip{U_1}{U_2}_{\dot H^s}
 =\int_{\R^n}U_1^m U_2\,\dd x.
\end{equation*}
Then $0<\ip{U_1}{U_2}_{\dot H^s}\le\mathcal S_{s,n}^{\frac{n}{2s}}$, and
\begin{equation}\label{eq:bubble-distance-overlap}
 \norm{U_1-U_2}_{\dot H^s}^2
 =2\mathcal S_{s,n}^{\frac{n}{2s}}-2\ip{U_1}{U_2}_{\dot H^s}.
\end{equation}
To prove that $\ip{U_1}{U_2}_{\dot H^s}\to0$ as $q_{12}\to0$,
we use weak convergence under translations and dilations.
Let $1<r<\infty$ and $\psi\in L^r(\R^n)$. For $z\in\R^n$
and $\lambda>0$, set
\[
 (T^{(r)}_{z,\lambda}\psi)(x)
 =\lambda^{\frac{n}{r}}\psi(\lambda(x-z)).
\]
\begin{lemma}\label{lem:weak-action}
If
\[
 \lambda_k+\frac{1}{\lambda_k}+\lambda_k|z_k|^2\to\infty,
\]
then $T^{(r)}_{z_k,\lambda_k}\psi\rightharpoonup0$ in $L^r(\R^n)$.
\end{lemma}

\begin{proof}
First take $\psi,\varphi\in C_c^\infty(\R^n)$.
If $\lambda_k\to0$, then
\[
 \bigl|\ip{T^{(r)}_{z_k,\lambda_k}\psi}{\varphi}\bigr|
 \le \lambda_k^{\frac{n}{r}}\norm{\psi}_{L^\infty}
                            \norm{\varphi}_{L^1}\to0.
\]
If $\lambda_k\to\infty$, the change of variables
$y=\lambda_k(x-z_k)$ yields
\[
 \bigl|\ip{T^{(r)}_{z_k,\lambda_k}\psi}{\varphi}\bigr|
 \le \lambda_k^{-\frac{n}{r'}}\norm{\psi}_{L^1}
                               \norm{\varphi}_{L^\infty}\to0,
\]
where $r'=\frac{r}{r-1}$.

If $0<c\le\lambda_k\le C$, the assumption implies
$|z_k|\to\infty$. Since $\psi$ and $\varphi$ have compact
support,
$\ip{T^{(r)}_{z_k,\lambda_k}\psi}{\varphi}=0$
for all sufficiently large $k$.
Every subsequence has a further subsequence $(k_j)$ satisfying
$\ip{T^{(r)}_{z_{k_j},\lambda_{k_j}}\psi}{\varphi}\to0$.
Hence
\[
 \ip{T^{(r)}_{z_k,\lambda_k}\psi}{\varphi}\to0
 \qquad\text{for }\psi,\varphi\in C_c^\infty(\R^n).
\]
By the definition of 
$T^{(r)}_{z,\lambda}\psi$, we easily  get that
$T^{(r)}_{z_k,\lambda_k}\psi\rightharpoonup0$
for any $\psi\in L^r(\R^n)$.
\end{proof}

The next lemma characterizes the convergence of $\ip{U_{1,k}}{U_{2,k}}_{\dot H^s}$
to zero in terms of $q(U_{1,k},U_{2,k})$.
\begin{lemma}\label{lem:overlap-separation}
Let $(U_{1,k})$ and $(U_{2,k})$ be sequences of normalized bubbles. Then
\begin{equation}\label{eq:overlap-q}
 \lim_{k\to\infty}\ip{U_{1,k}}{U_{2,k}}_{\dot H^s}=0
 \quad\text{if and only if}\quad
 \lim_{k\to\infty}q(U_{1,k},U_{2,k})=0.
\end{equation}
\end{lemma}

\begin{proof}
By translation and dilation invariance, take
$U_{1,k}=U[0,1]$ and $U_{2,k}=U[z_k,\lambda_k]$.
If $q(U_{1,k},U_{2,k})\to0$, then
\[
 \lambda_k+\frac{1}{\lambda_k}+\lambda_k|z_k|^2\to\infty
\]
by \eqref{eq:qij}. \Cref{lem:weak-action} implies that
$U_{2,k}\rightharpoonup0$ in $L^q$. Testing against
$U[0,1]^m\in L^p$, we obtain
\[
 \lim_{k\to\infty} \ip{U_{1,k}}{U_{2,k}}_{\dot H^s}
 =\lim_{k\to\infty}\int_{\R^n} U[0,1]^m U_{2,k}\,\dd x=0.
\]

Conversely, suppose that
$\ip{U_{1,k}}{U_{2,k}}_{\dot H^s}\to0$ and
$q(U_{1,k},U_{2,k})\not\to0$. After passing to a subsequence,
$q(U_{1,k},U_{2,k})\ge\varepsilon$ for some $\varepsilon>0$.
By \eqref{eq:qij}, $(z_k,\lambda_k)$ belongs to a compact
subset of $\R^n\times(0,\infty)$. The function
\[
 (z,\lambda)\mapsto
 \ip{U[0,1]}{U[z,\lambda]}_{\dot H^s}
\]
is continuous and positive on that compact set, so $\ip{U_{1,k}}{U_{2,k}}_{\dot H^s}\not\to0$. This is a contradiction.
\end{proof}

The following we  use \eqref{eq:bubble-distance-overlap} and \eqref{eq:overlap-q}
to compare  $(z_1,\lambda_1)$ and $(z_2,\lambda_2)$
of the two bubbles.
\begin{lemma}\label{lem:parameter-recovery}
For any $r>0$, there is $\varepsilon_{n,s,r}=\varepsilon(n,s,r)>0$ 
such that for $U_1=U[z_1,\lambda_1]$ and $U_2=U[z_2,\lambda_2]$,
\begin{equation}\label{eq:parameter-recovery-hyp}
 \norm{U_1-U_2}_{\dot H^s}<\varepsilon_{n,s,r}
\end{equation}
implies
\[
 \left(\log\frac{\lambda_1}{\lambda_2}\right)^2
 +\lambda_2^2|z_1-z_2|^2<r^2.
\]
\end{lemma}

\begin{proof}
Suppose \eqref{eq:parameter-recovery-hyp} fails for some $r>0$. By translation and
dilation invariance, take $U_{2,k}=U[0,1]$ and $U_{1,k}=U[z_k,\lambda_k]$, there hold that
\[
 \norm{U_{1,k}-U[0,1]}_{\dot H^s}\to0,
 \qquad (\log\lambda_k)^2+|z_k|^2\ge r^2.
\]
By \eqref{eq:bubble-distance-overlap},
$\ip{U_{1,k}}{U[0,1]}_{\dot H^s}\to\mathcal S_{s,n}^{\frac{n}{2s}}>0$.
Thus \eqref{eq:overlap-q} and \eqref{eq:qij} yield a subsequence
with $z_k\to z$ and $\lambda_k\to\lambda>0$.
By continuity, $U[z,\lambda]=U[0,1]$. The explicit formula then
implies $z=0$ and $\lambda=1$, a contradiction.
\end{proof}
We next compare the sums $\widetilde\sigma=\sum\limits_{i=1}^{\nu}\widetilde U_i$
and $\sigma=\sum\limits_{j=1}^{\nu}U_j$ in $\dot H^s$.
Let $\widetilde\Qint$ and $\Qint$ denote the quantities in
\eqref{eq:qij} for $(\widetilde U_i)_{i=1}^{\nu}$ and
$(U_j)_{j=1}^{\nu}$, respectively.

\begin{lemma}\label{lem:matching}
For  $\nu\in\N$, for   a function $\varrho(t)=\varrho_{n,s,\nu}(t)$ satisfies
$\varrho(t)\to 0$   as
$t\to0^+$,   and for some  $\varepsilon_{n,s,\nu}>0$
satisfies
\begin{equation}\label{eq:matching-hyp}
 \widetilde\Qint+\norm{\sigma-\widetilde\sigma}_{\dot H^s}
 \le t\le\varepsilon_{n,s,\nu},
\end{equation}
then there exists a permutation $\pi$ of $\{1,\ldots,\nu\}$ such that
\begin{equation}\label{eq:matching-concl}
 \Qint+\max_{1\le i\le\nu}
 \norm{U_{\pi(i)}-\widetilde U_i}_{\dot H^s}\le\varrho(t).
\end{equation}
\end{lemma}
\begin{proof}
Suppose \eqref{eq:matching-hyp} holds for a sequence $t_k\to0$.
By \eqref{eq:overlap-q} and \eqref{eq:matching-hyp},
$\norm{\widetilde\sigma_k}_{\dot H^s}^2$ and
$\norm{\sigma_k}_{\dot H^s}^2$ tend to
$\nu\mathcal S_{s,n}^{\frac{n}{2s}}$.
Because the cross terms in $\norm{\sigma_k}_{\dot H^s}^2$ are
positive, $\ip{U_{j,k}}{U_{\ell,k}}_{\dot H^s}\to0$ for
$j\ne\ell$. Then $\Qint_k\to0$ by \eqref{eq:overlap-q}.
Expanding $\norm{\sigma_k-\widetilde\sigma_k}_{\dot H^s}^2$ yields
\begin{equation}\label{eq:cross-sum-detailed}
 \sum_{i,j}\ip{\widetilde U_{i,k}}{U_{j,k}}_{\dot H^s}
 \to\nu\mathcal S_{s,n}^{\frac{n}{2s}}.
\end{equation}

Pass to a subsequence such that
$\ip{\widetilde U_{i,k}}{U_{j,k}}_{\dot H^s}$ converges
for every $i,j$. Fix $i$ and normalize
$\widetilde U_{i,k}=U[0,1]$.
If the limits for $j\ne\ell$ are 
positive, then by \eqref{eq:overlap-q} and \eqref{eq:qij},
$(z_{j,k},\lambda_{j,k})$ and $(z_{\ell,k},\lambda_{\ell,k})$
lie in a fixed compact subset of $\R^n\times(0,\infty)$.
 Hence
\[
 \liminf_{k\to\infty}q(U_{j,k},U_{\ell,k})>0,
\]
contradicting $\Qint_k\to0$. Interchanging
$(\widetilde U_{i,k})_{i=1}^{\nu}$ and
$(U_{j,k})_{j=1}^{\nu}$ and using
$\widetilde\Qint_k\to0$, we find that, for each fixed $j$,
at most one index $i$ satisfies
\[
 \lim_{k\to\infty}
 \ip{\widetilde U_{i,k}}{U_{j,k}}_{\dot H^s}>0.
\]

Each cross-term limit is at most
$\mathcal S_{s,n}^{\frac{n}{2s}}$,
\eqref{eq:cross-sum-detailed} implies that there is a permutation
$\pi$ of $\{1,\ldots,\nu\}$ such that
\[
 \ip{\widetilde U_{i,k}}{U_{\pi(i),k}}_{\dot H^s}
 \to\mathcal S_{s,n}^{\frac{n}{2s}},
 \qquad i=1,\ldots,\nu.
\]
By \eqref{eq:bubble-distance-overlap},
$\max_{1\le i\le\nu}
\norm{U_{\pi(i),k}-\widetilde U_{i,k}}_{\dot H^s}\to0$.
 If the uniform estimate failed, there  exist $c>0$ and a sequence
satisfying \eqref{eq:matching-hyp} as $t_k\to0$ such that
\[
 \Qint_k+\min_{\pi}\max_{1\le i\le\nu}
 \norm{U_{\pi(i),k}-\widetilde U_{i,k}}_{\dot H^s}\ge c
 \qquad\text{for any }k,
\]
a contradiction.
\end{proof}

After relabeling, we compare $(z_i,\lambda_i)$ with
$(z_i^0,\lambda_i^0)$ for every $i$. For convenience,
write $z:=(z_i)_{i=1}^{\nu}$,
$\lambda:=(\lambda_i)_{i=1}^{\nu}$ and
$\sigma_H(z,\lambda):=\sum\limits_i U_H(z_i,\lambda_i)$.
For fixed $(z^0,\lambda^0)$, use the coordinates
\begin{equation}\label{eq:coordinates}
 t_i=\log\frac{\lambda_i}{\lambda_i^0},\qquad y_i=\lambda_i^0(z_i-z_i^0),
\end{equation}
 we get
\begin{equation}\label{eq:chart}
 \sum\limits_{i=1}^\nu(|t_i|^2+|y_i|^2)<r^2.
\end{equation}
In this section, we first minimize over $\sum_{i=1}^{\nu}(|t_i|^2+|y_i|^2)\le r^2$. And using an explicit boundary estimate, we show that every minimizer satisfies
\eqref{eq:chart}.
\medskip

Let $P_i=(z_i,\lambda_i^{-1})$ and $P_i^0=(z_i^0,(\lambda_i^0)^{-1})$
in   $\mathbb H^{n+1}=\R^n\times(0,\infty)$.
The hyperbolic distance satisfies
\begin{equation}\label{eq:hyperbolic-distance}
 2\cosh d_{\mathbb H}(P_i,P_j)=\frac{\lambda_i}{\lambda_j}+\frac{\lambda_j}{\lambda_i}
 +\lambda_i\lambda_j|z_i-z_j|^2.
\end{equation}
Next we use \eqref{eq:hyperbolic-distance} to compare $q_{ij}(z,\lambda)$ and $q_{ij}(z^0,\lambda^0)$.

\begin{lemma}\label{lem:chart-separation}
For fixed $r_1>0$, there exists $C=C(n,s,r_1)$ such that if $0<r\le r_1$ and $\sum\limits_i(|t_i|^2+|y_i|^2)\le r^2$, then
\begin{equation}\label{eq:q-comparable}
 e^{-Cr}q_{ij}(z^0,\lambda^0)\le q_{ij}(z,\lambda)\le e^{Cr}q_{ij}(z^0,\lambda^0)\qquad(i\ne j).
\end{equation}
\end{lemma}
\begin{proof}
By \eqref{eq:hyperbolic-distance},
\[2\cosh d_{\mathbb H}(P_i,P_i^0)=e^{t_i}+e^{-t_i}+e^{t_i}|y_i|^2
\le2+C_{r_1}(|t_i|^2+|y_i|^2).\]
Hence $d_{\mathbb H}(P_i,P_i^0)\le C_{r_1}r$.
By \eqref{eq:qij} and \eqref{eq:hyperbolic-distance}, the triangle
inequality and $|(\log\cosh D)'|\le1$ imply \eqref{eq:q-comparable}.
\end{proof}
For $U_i=U[z_i,\lambda_i]$, define as in \cite{ChenKimWei}
\begin{equation}\label{eq:tangents}
 Z_i^{n+1}=\lambda_i\partial_{\lambda_i}U_i,\qquad
 Z_i^a=\lambda_i^{-1}\partial_{z_i^a}U_i,\quad 1\le a\le n.
\end{equation}
Differentiating $(-\Delta)^s U_i=U_{H,i}=U_i^m$, where
$U_{H,i}:=U_H(z_i,\lambda_i)$, we obtain
\begin{equation}\label{eq:Sob-tangents}
 (-\Delta)^s Z_i^{n+1}=\lambda_i\partial_{\lambda_i}U_{H,i},\qquad
 (-\Delta)^s Z_i^a=\lambda_i^{-1}\partial_{z_i^a}U_{H,i},
 \quad 1\le a\le n,
\end{equation}
and
\begin{equation}\label{eq:tangent-duality}
 (-\Delta)^s Z_i^a=mU_i^{m-1}Z_i^a,\qquad 1\le a\le n+1.
\end{equation}
For $z=0$, $\lambda=1$,  and $\alpha=\frac{n+2s}{2}$,
\begin{equation}\label{eq:normalized-HLS-tangents}
\begin{aligned}
 (-\Delta)^s Z^{n+1}(x)
 &=\alpha c_{n,s}\frac{1-|x|^2}{(1+|x|^2)^{\alpha+1}},\\
 (-\Delta)^s Z^a(x)
 &=2\alpha c_{n,s}\frac{x_a}{(1+|x|^2)^{\alpha+1}},
 \qquad 1\le a\le n.
\end{aligned}
\end{equation}
Since $Z_i^a=\mathscr D^S_{z_i,\lambda_i}Z^a$ and
$(-\Delta)^s Z_i^a=\mathscr D^H_{z_i,\lambda_i}(-\Delta)^s Z^a$,
\cref{lem:critical-actions} implies
\begin{equation}\label{eq:tangent-bounds}
 \norm{(-\Delta)^s Z_i^a}_{L^p}
 +\norm{(-\Delta)^s Z_i^a}_{\dot H^{-s}}
 +\norm{Z_i^a}_{L^q}
 +\norm{Z_i^a}_{\dot H^s}\le C_{n,s}.
\end{equation}

In the coordinates \eqref{eq:coordinates}, $\sigma_H$ is $C^2$ in
$L^p$ and $\dot H^{-s}$, with uniformly bounded first and second
derivatives on $\sum_i(|t_i|^2+|y_i|^2)\le r_1^2$
(see Appendix~\ref{app:bubbles}).

To estimate linear combinations of $(-\Delta)^s Z_i^a$, consider
the Gram matrix
\begin{equation}\label{eq:Gram}
 G_{ia,jb}(z,\lambda)=\ip{Z_i^a}{(-\Delta)^s Z_j^b}.
\end{equation}

\begin{lemma}\label{lem:Gram}
For fixed $\nu$, there exist $\delta_1,c_0,C_0>0$ such that,
if $\Qint\le\delta_1$, then
\begin{equation}\label{eq:Gram-coercive}
 c_0\sum_{i,a}|c_{i,a}|^2
 \le\norm{\sum_{i,a}c_{i,a}(-\Delta)^s Z_i^a}_{\dot H^{-s}}^2
 \le C_0\sum_{i,a}|c_{i,a}|^2
\end{equation}
and
\begin{equation}\label{eq:Gram-Lp}
 \norm{\sum_{i,a}c_{i,a}(-\Delta)^s Z_i^a}_{L^p}
 \le C_0\left(\sum_{i,a}|c_{i,a}|^2\right)^{\frac{1}{2}}
\end{equation}
for all real coefficients $c_{i,a}$.
\end{lemma}

\begin{proof}
By \cref{lem:critical-actions}, the matrix
$(G_{ia,ib})_{a,b=1}^{n+1}$ is independent of $z_i$ and $\lambda_i$.
The functions in \eqref{eq:normalized-HLS-tangents} are linearly
independent, so $(G_{ia,ib})_{a,b=1}^{n+1}$ is positive definite.

For $i\ne j$, normalize $U_i=U[0,1]$. By \eqref{eq:qij} and
\cref{lem:weak-action}, $(-\Delta)^s Z_j^b\rightharpoonup0$ in
$L^p$ as $q_{ij}\to0$. Testing against $Z_i^a\in L^q$, we obtain
$G_{ia,jb}\to0$. Since $\nu$ is fixed, \eqref{eq:Gram-coercive}
follows for sufficiently small $\delta_1$.
Estimate \eqref{eq:Gram-Lp} follows from \eqref{eq:tangent-bounds}
and the Cauchy--Schwarz inequality.
\end{proof}
Fix a sufficiently small $r_1>0$ and take
$0<\delta_0\le e^{-Cr_1}\delta_1$, where $C$ is the constant in
\eqref{eq:q-comparable}. For $\sum\limits_i(|t_i|^2+|y_i|^2)\le r_1^2$,
\eqref{eq:q-comparable} yields
\[
 \Qint(z,\lambda)\le e^{Cr_1}\Qint(z^0,\lambda^0).
\]
Fixed $(z^0,\lambda^0)$, write $\vartheta$ and
$\widetilde\vartheta$ for the coordinates of $(z,\lambda)$ and
$(\widetilde z,\widetilde\lambda)$ in \eqref{eq:coordinates},
respectively.

\begin{lemma}\label{lem:inverse-chart}
There exist $0<r_0\le r_1$ and $c,C>0$ such that, if
$\Qint(z^0,\lambda^0)\le\delta_0$ and
$|\vartheta|,|\widetilde\vartheta|\le r_0$, then
\begin{equation}\label{eq:inverse-Lp}
 \norm{\sigma_H(z,\lambda)-\sigma_H(\widetilde z,\widetilde\lambda)}_{L^p}
 \le C\norm{\sigma_H(z,\lambda)-\sigma_H(\widetilde z,\widetilde\lambda)}_{\dot H^{-s}}
\end{equation}
and
\begin{equation}\label{eq:inverse-parameter}
 c|\vartheta-\widetilde\vartheta|
 \le\norm{\sigma_H(z,\lambda)-\sigma_H(\widetilde z,\widetilde\lambda)}_{\dot H^{-s}}
 \le C|\vartheta-\widetilde\vartheta|.
\end{equation}
\end{lemma}

\begin{proof}
Differentiation in \eqref{eq:coordinates} yields
\begin{equation}\label{eq:coordinate-derivatives}
 \partial_{t_i}\sigma_H(z,\lambda)=(-\Delta)^s Z_i^{n+1},\qquad
 \partial_{y_i^a}\sigma_H(z,\lambda)=e^{t_i}(-\Delta)^s Z_i^a.
\end{equation}
 Since $|t_i|\le r_1$,
\cref{lem:Gram} implies
\[
 \norm{D\sigma_H(z,\lambda)[\widetilde\vartheta-\vartheta]}_{\dot H^{-s}}\ge c_1|\widetilde\vartheta-\vartheta|,
 \qquad
 \norm{D\sigma_H(z,\lambda)[\widetilde\vartheta-\vartheta]}_{L^p}\le C_1|\widetilde\vartheta-\vartheta|.
\]
We can use Taylor formula and $C^2$ bounds in
Appendix~\ref{app:bubbles} to estimate the remainder 
\[
 \sigma_H(\widetilde z,\widetilde\lambda)-\sigma_H(z,\lambda)
 =D\sigma_H(z,\lambda)[\widetilde\vartheta-\vartheta]+R,
 \qquad
 \norm R_{L^p}+\norm R_{\dot H^{-s}}\le C_2|\widetilde\vartheta-\vartheta|^2.
\]
Since $|\widetilde\vartheta-\vartheta|\le 2r_0$, choosing
$r_0$ satisfies $2C_2r_0\le\frac{c_1}{2}$, one deduce that 
\[
 \norm{\sigma_H(z,\lambda)-\sigma_H(\widetilde z,\widetilde\lambda)}_{L^p}
 \le C|\widetilde\vartheta-\vartheta|
 \le C'\norm{\sigma_H(z,\lambda)-\sigma_H(\widetilde z,\widetilde\lambda)}_{\dot H^{-s}}.
\]
This proves \eqref{eq:inverse-Lp} and the lower bound in
\eqref{eq:inverse-parameter}. The upper bound  in
\eqref{eq:inverse-parameter} follows from
\eqref{eq:Hminus-embed}.
\end{proof}

For $\Qint(z^0,\lambda^0)\le\delta_0$, set
\begin{equation}\label{eq:F-normal}
 F_{i,a}(z,\lambda,f)=\ip{f-\sigma_H(z,\lambda)}{Z_i^a}
\end{equation}
and
\begin{equation}\label{eq:Jweak}
 J_f(z,\lambda)=\frac12\norm{f-\sigma_H(z,\lambda)}_{\dot H^{-s}}^2.
\end{equation}
The critical point equations for $J_f$ are
\begin{equation}\label{eq:normal-equations}
 F_{i,a}(z,\lambda,f)=0,\qquad
 i=1,\ldots,\nu,\quad a=1,\ldots,n+1.
\end{equation}
\begin{proposition}\label{prop:weak-projection}
For sufficiently small  $r_0$,  there exists $\rho_{\rm w}>0$
such that, if
\[
 \left\|f-\sum_{i=1}^{\nu}U_H(z_i^0,\lambda_i^0)\right\|_{L^p}
 \le\rho_{\rm w},
\]
then $J_f$ has a unique minimizer on $|\vartheta|\le r_0$.
The minimizer is the unique solution of \eqref{eq:normal-equations}
in $|\vartheta|<r_0$.
\end{proposition}

\begin{proof}
Write $\sigma_H(z,\lambda)=\sum\limits_{i=1}^{\nu}U_H(z_i,\lambda_i)$. In the coordinates \eqref{eq:coordinates},
\begin{multline}\label{eq:Hessian}
 D^2J_f(z,\lambda)[h,h]
 =\norm{D\sigma_H(z,\lambda)[h]}_{\dot H^{-s}}^2\\
 -\ip{(-\Delta)^{-s}(f-\sigma_H(z,\lambda))}
       {D^2\sigma_H(z,\lambda)[h,h]}.
\end{multline}
By \eqref{eq:Hminus-embed} and \eqref{eq:inverse-parameter},
$\norm{f-\sigma_H(z,\lambda)}_{\dot H^{-s}}\le C(\rho_{\rm w}+r_0)$
on $|\vartheta|\le r_0$. Hence \cref{lem:Gram},
\eqref{eq:coordinate-derivatives}, and the $C^2$ bound in
Appendix~\ref{app:bubbles} imply
\[
 D^2J_f(z,\lambda)[h,h]
 \ge \bigl(c-C(\rho_{\rm w}+r_0)\bigr)|h|^2.
\]
Thus $J_f$ is strictly convex for sufficiently small $r_0$ and $\rho_{\rm w}$.

By \eqref{eq:Hminus-embed} and \eqref{eq:inverse-parameter}, the
$\dot H^{-s}$ distance is greater than or equal to $c'r_0-C\rho_{\rm w}$
on $|\vartheta|=r_0$ and less than or equal to $C\rho_{\rm w}$ at
$\vartheta=0$.
 For fixed $r_0$ and sufficiently
small $\rho_{\rm w}$, the minimum on $|\vartheta|\le r_0$ is 
attained in $|\vartheta|<r_0$ and is unique by strict convexity.
Finally, \eqref{eq:coordinate-derivatives} yields
$\partial_{t_i}J_f=-F_{i,n+1}$ and
$\partial_{y_i^a}J_f=-e^{t_i}F_{i,a}$.
Hence the minimizer is the unique solution of
\eqref{eq:normal-equations} in $|\vartheta|<r_0$.
\end{proof}
For $\epsilon>0$, let
$\sigma_\epsilon=\sum\limits_{i=1}^{\nu}U_H(z_i^\epsilon,\lambda_i^\epsilon)$
satisfy
\[
 \norm{f-\sigma_\epsilon}_{L^p}
 \le d(f,\Mcal_{\mathrm{HLS}}^{(\nu)})+\epsilon.
\]

\begin{lemma}\label{lem:near-minimizer-localization}
For $\delta_0$ sufficiently small, there exists
$\rho_1=\rho_1(n,s,\nu)>0$ such that, if
$\Qint(z^0,\lambda^0)\le\delta_0$ and
\[
 \left\|f-\sum_{i=1}^{\nu}U_H(z_i^0,\lambda_i^0)\right\|_{L^p}
 \le\rho_1,\qquad 0<\epsilon\le\rho_1,
\]
then, after relabeling the bubbles in $\sigma_\epsilon$,
\begin{equation}\label{eq:near-minimizer-in-chart}
 \sum_{i=1}^{\nu}\left[
 \left(\log\frac{\lambda_i^\epsilon}{\lambda_i^0}\right)^2
 +(\lambda_i^0)^2|z_i^\epsilon-z_i^0|^2
 \right]<\frac{r_0^2}{4}.
\end{equation}
\end{lemma}

\begin{proof}
Since $\sum\limits_{i=1}^{\nu}U_H(z_i^0,\lambda_i^0)
\in\Mcal_{\mathrm{HLS}}^{(\nu)}$, the triangle inequality yields
\[
 \left\|\sigma_\epsilon-\sum_{i=1}^{\nu}U_H(z_i^0,\lambda_i^0)
 \right\|_{L^p}\le 3\rho_1.
\]
Applying $(-\Delta)^{-s}$ and using \eqref{eq:Hminus-embed} and
\eqref{eq:K-isometry}, we obtain
\[
 \left\|\sum_{i=1}^{\nu}U[z_i^\epsilon,\lambda_i^\epsilon]
       -\sum_{i=1}^{\nu}U[z_i^0,\lambda_i^0]\right\|_{\dot H^s}
 \le 3C\rho_1.
\]
Choose  sufficiently small $\delta_0$ and $\rho_1$ that
$t=\delta_0+3C\rho_1$ satisfies
\[
 t\le\varepsilon_{n,s,\nu},\qquad
 \varrho(t)<\varepsilon\left(n,s,\frac{r_0}{2\sqrt{\nu}}\right).
\]
By \cref{lem:matching}, after relabeling,
\[
 \max_{1\le i\le\nu}
 \norm{U[z_i^\epsilon,\lambda_i^\epsilon]
       -U[z_i^0,\lambda_i^0]}_{\dot H^s}\le\varrho(t).
\]
Applying \cref{lem:parameter-recovery} with
$r=\frac{r_0}{2\sqrt{\nu}}$ and summing over $i$ proves
\eqref{eq:near-minimizer-in-chart}.
\end{proof}
\begin{proof}[Proof of \cref{thm:weak-strong}]
Take $\rho_0=\min\{\rho_{\rm w},\rho_1\}$. By \cref{prop:weak-projection},
$J_f$ has a unique minimizer $(z,\lambda)$ in $|\vartheta|<r_0$.
 Then $r=f-\sigma_H(z,\lambda)$ satisfies
\eqref{eq:orthogonality-main}.

Set $\delta_f:=d(f,\Mcal_{\mathrm{HLS}}^{(\nu)})$. Fix
$0<\epsilon\le\rho_0$ and let
$\sigma_\epsilon=\sum\limits_{i=1}^{\nu}U_H(z_i^\epsilon,\lambda_i^\epsilon)$
satisfy
\begin{equation}\label{eq:epsilon-minimizer-main}
 \norm{f-\sigma_\epsilon}_{L^p}\le\delta_f+\epsilon.
\end{equation}
By \cref{lem:near-minimizer-localization}, the parameters of
$\sigma_\epsilon$ satisfy \eqref{eq:near-minimizer-in-chart} after
relabeling. Using the minimizing
property of $(z,\lambda)$, we have
$J_f(z,\lambda)\le J_f(z^\epsilon,\lambda^\epsilon)$.
Thus, by the triangle inequality and \eqref{eq:Hminus-embed},
\[
 \norm{\sigma_H(z,\lambda)-\sigma_\epsilon}_{\dot H^{-s}}
 \le 2\norm{f-\sigma_\epsilon}_{\dot H^{-s}}
 \le C(\delta_f+\epsilon).
\]
Applying \eqref{eq:inverse-parameter} and \eqref{eq:inverse-Lp}, we obtain
\begin{equation}\label{eq:near-minimizer-comparison-main}
 \left(\sum_{i=1}^{\nu}\left[
 \left(\log\frac{\lambda_i}{\lambda_i^\epsilon}\right)^2
 +(\lambda_i^0)^2|z_i-z_i^\epsilon|^2
 \right]\right)^{\frac{1}{2}}
 +\norm{\sigma_H(z,\lambda)-\sigma_\epsilon}_{L^p}
 \le C(\delta_f+\epsilon).
\end{equation}
By \eqref{eq:epsilon-minimizer-main},
\eqref{eq:near-minimizer-comparison-main}, and the triangle inequality,
$\norm{f-\sigma_H(z,\lambda)}_{L^p}\le C(\delta_f+\epsilon)$.
Letting $\epsilon\to 0^+$ proves the upper bound in
\eqref{eq:distance-comparison-main}. The lower bound follows from
$\sigma_H(z,\lambda)\in\Mcal_{\mathrm{HLS}}^{(\nu)}$.
\end{proof}

\section{Local multi-bubble stability}\label{sec:local-proof}
Fix $\nu\in\N$. Let $f\in L^p(\R^n)$ be real-valued function and  
$\varepsilon\in\{-1,1\}$. Define $t$ by \eqref{eq:t-Gamma}.
For $\delta>0$, consider the condition
\begin{equation}\label{eq:local-neighborhood}
 \norm{f-\varepsilon\sum_{i=1}^{\nu}
 U_H(\widetilde z_i,\widetilde\lambda_i)}_{L^p}\le\delta,
 \qquad
 \Qint(\widetilde z,\widetilde\lambda)\le\delta
\end{equation}
for some $\widetilde z_i\in\R^n$ and $\widetilde\lambda_i>0$,
$i=1,\ldots,\nu$.
\begin{theorem}\label{thm:local-HLS}
For some $\delta,\varepsilon_0,C>0$, depending only on $n$,
$s$, and $\nu$, assume
\eqref{eq:local-neighborhood} and $t\le\varepsilon_0$. There are
bubbles $U_{H,i}=U_H(z_i,\lambda_i)$, $1\le i\le\nu$, such that 
\[
 r=f-\varepsilon\sum_{i=1}^{\nu}U_{H,i}
\]
satisfies
\begin{align}
 \Qint&\le Ct,\label{eq:local-Q}\\
 \ip{\varepsilon r}{Z_i^a}&=0,\qquad
 1\le i\le\nu,\quad 1\le a\le n+1,\label{eq:local-orthogonality}\\
 \norm{r}_{L^p}&\le C\OmH(t).\label{eq:local-HLS-estimate}
\end{align}
For $\nu=1$, $\norm{r}_{L^p}\le Ct$ in every dimension.
\end{theorem}

We apply the following  estimate to
$v=(-\Delta)^{-s}(\varepsilon f)$. For $0<t\le1$, define
\begin{equation}\label{eq:omegaS}
 \OmS(t)=
 \begin{cases}
 t, & \nu=1\ \text{or }n<6s,\\
 t\left(1+\log\frac{1}{t}\right)^{\frac{1}{2}},
     & \nu\ge2,\ n=6s,\\
 t^{\frac{m}{2}}, & \nu\ge2,\ n>6s,
 \end{cases}
\end{equation}
and set $\OmS(0)=0$.

The distance estimate \eqref{eq:Sob-distance} is due to Chen, Kim and Wei
\cite[Theorem~1.1]{ChenKimWei}. Their proof also yields
\eqref{eq:Sob-Q} for the bubbles in \eqref{eq:Sob-distance}.

\begin{theorem}\label{thm:Sob-enhanced}
For each $\nu\in\N$, there exist $\delta_2,\varepsilon_2,C_2>0$,
depending only on $n,s,\nu$, with the following property.
Suppose $u\in\dot H^s(\R^n)$ is real-valued, $\GamS(u)\le\varepsilon_2$,
and
\begin{equation}\label{eq:Sob-near}
 \norm{u-\sum_{i=1}^{\nu}U[\widetilde z_i,\widetilde\lambda_i]}_{\dot H^s}
 \le\delta_2
\end{equation}
for a $\delta_2$-interacting family. Then there are bubbles
$U_i=U[z_i,\lambda_i]$ satisfying
\begin{align}
 \Qint &\le C_2\GamS(u),\label{eq:Sob-Q}\\
 \norm{u-\sum_{i=1}^{\nu}U_i}_{\dot H^s}
 &\le C_2\OmS(\GamS(u)).\label{eq:Sob-distance}
\end{align}
\end{theorem}
To estimate $\sigma^m-\sum_iU_i^m$ in $L^p$ for $\sigma=\sum_iU_i$,
we use the following two-bubble estimate.

\begin{lemma}\label{lem:two-bubble}
There exist $\delta,C>0$, depending only on $n,s$, such that, if
$q_{ij}\le\delta$, then
\begin{equation}\label{eq:two-bubble}
 \norm{U_i^{m-1}U_j\chi_{\{U_i\ge U_j\}}}_{L^p}
 \le C\OmH(q_{ij}).
\end{equation}
\end{lemma}
\begin{proof}
By \cref{lem:normal-form}, we  assume $z_i=Re_1$, $z_j=-Re_1$, and
$\lambda_i=\lambda_j=1$ for some $R\ge2$.
Then \eqref{eq:qij} gives $q_{ij}=(2+4R^2)^{-\frac{n-2s}{2}}$.
In the coordinates $y=x-Re_1$, the condition $U_i\ge U_j$
becomes $y_1\ge-R$.
For $|y|\le R$, we have $|y+2Re_1|\ge R$. For $|y|>R$ and
$y_1\ge-R$, we  get $|y+2Re_1|\ge|y|$. Hence
\[
 \int_{\{U_i\ge U_j\}}U_i^{(m-1)p}U_j^p\,\dd x
 \le C R^{-(n-2s)p}
 \left(1+\int_1^R r^{n-1-(n-2s)(m-1)p}\,\dd r\right)
 +C R^{-n}.
\]
Since $(n-2s)(m-1)p-n=\frac{n(m-2)}{m}$, it follows that
\[
 \int_{\{U_i\ge U_j\}}U_i^{(m-1)p}U_j^p\,\dd x
 \le C
 \begin{cases}
 R^{-(n-2s)p}, & m>2,\\
 R^{-n}(1+\log R), & m=2,\\
 R^{-n}, & 1<m<2.
 \end{cases}
\]
As $m=2$,  $n=6s$ and $\frac{1}{p}=\frac{2}{3}$.
Using $q_{ij}=(2+4R^2)^{-\frac{n-2s}{2}}$
and $\frac{n}{p}=\frac{(n-2s)m}{2}$ proves \eqref{eq:two-bubble}.

\end{proof}

To estimate $\sigma^m-\sum\limits_{i=1}^{\nu}U_i^m$ in $L^p$,
we apply Lemma~\ref{lem:two-bubble} to  $U_i,U_j$ with $i\ne j$.
\begin{proposition}\label{prop:interaction}
For fixed $\nu$, there are $\delta_3,C>0$ such that, if $\sigma=\sum\limits_{i=1}^{\nu}U_i$ and $\Qint\le\delta_3$, then
\begin{equation}\label{eq:interaction}
 \norm{\sigma^m-\sum_{i=1}^{\nu}U_i^m}_{L^p}\le C\OmH(\Qint).
\end{equation}
\end{proposition}
\begin{proof}
For $a_i\ge0$, choose $a_k=\max_i a_i$. It is easy to check that
\[
 0\le \Big(\sum_i a_i\Big)^m-\sum_i a_i^m
 \le m(\nu a_k)^{m-1}\sum_{j\ne k}a_j
 \le C_{m,\nu}\sum_{i\ne j}a_i^{m-1}a_j\chi_{\{a_i\ge a_j\}}.
\]
Take $a_i=U_i(x)$. By the triangle inequality in $L^p$ and
Lemma~\ref{lem:two-bubble},
\[
 \norm{\sigma^m-\sum_{i=1}^{\nu}U_i^m}_{L^p}
 \le C\sum_{i\ne j}\OmH(q_{ij})
 \le C\nu(\nu-1)\OmH(\Qint).
\]
\end{proof}

\begin{proof}[Proof of \cref{thm:local-HLS}]
Put $v=(-\Delta)^{-s}(\varepsilon f)$.
The hypothesis and \eqref{eq:Hminus-embed} give
\begin{equation}\label{eq:v-near}
 \left\|v-\sum_i U[\widetilde z_i,\widetilde\lambda_i]\right\|_{\dot H^s}
 \le C\delta,\qquad
 \norm f_{L^p}\le\delta+\nu \mathcal S_{s,n}^{\frac{n}{2sp}}.
\end{equation}
Hence $\GamS(v)\le Ct$ by \cref{prop:transfer}.
Choose   small enough $\delta,\varepsilon_0$ to apply \cref{thm:Sob-enhanced} and let $\widehat\sigma:=\sum\limits_i U[\widehat z_i,\widehat\lambda_i]$,
there hold that  
\begin{equation}\label{eq:local-Sob-output}
 \norm{v-\widehat\sigma}_{\dot H^s}\le C\OmS(t),\qquad
 \Qint(\widehat z,\widehat\lambda)\le Ct.
\end{equation}
Set $\widehat{\sigma}_H=\sum_iU[\widehat z_i,\widehat\lambda_i]^m$.
By the triangle inequality,
\begin{equation}\label{eq:three-terms}
\begin{aligned}
 \norm{\varepsilon f-\widehat{\sigma}_H}_{L^p}
 &\le \norm{\varepsilon f-|v|^{m-1}v}_{L^p}\\
 &\quad+\norm{|v|^{m-1}v-\widehat\sigma^m}_{L^p}
       +\norm{\widehat\sigma^m-\widehat{\sigma}_H}_{L^p}.
\end{aligned}
\end{equation}
Since $m(p-1)=1$, applying \eqref{eq:power-Lp} and using
\eqref{eq:v-near}, the HLS inequality, and the Sobolev embedding yields
\[
\begin{aligned}
 \norm{\varepsilon f-|v|^{m-1}v}_{L^p}
 &\le C\norm{\varepsilon |f|^{p-2}f-v}_{L^q}=Ct,\\
 \norm{|v|^{m-1}v-\widehat\sigma^m}_{L^p}
 &\le C\norm{v-\widehat\sigma}_{L^q}\le C\OmS(t).
\end{aligned}
\]
For $\nu\ge2$, decrease $\varepsilon_0$ so that
$\Qint(\widehat z,\widehat\lambda)\le\delta_3$.
By \cref{prop:interaction} and the bound $\OmH(At)\le C_A\OmH(t)$,
\[
 \norm{\widehat\sigma^m-\widehat{\sigma}_H}_{L^p}
 \le C\OmH(\Qint(\widehat z,\widehat\lambda))\le C\OmH(t).
\]
For $\nu=1$, $\widehat\sigma^m=\widehat{\sigma}_H$.
Since $t+\OmS(t)\le 2\OmH(t)$ for $0\le t\le1$, we obtain
\begin{equation}\label{eq:preliminary-local-approximation}
 d(\varepsilon f,\Mcal_{\mathrm{HLS}}^{(\nu)})
 \le\norm{\varepsilon f-\widehat{\sigma}_H}_{L^p}\le C\OmH(t).
\end{equation}

By \eqref{eq:local-Sob-output} and \eqref{eq:preliminary-local-approximation},
a further decrease of $\varepsilon_0$ ensures
$\Qint(\widehat z,\widehat\lambda)\le\delta_0$
and $\norm{\varepsilon f-\widehat{\sigma}_H}_{L^p}\le\rho_0$.
Apply \cref{thm:weak-strong} to $\varepsilon f$ with reference sum
$\widehat{\sigma}_H$. Write $\sigma_H=\sum_i U_H(z_i,\lambda_i)$
for the minimizing sum and set $r=f-\varepsilon\sigma_H$.
By \cref{thm:weak-strong} and \eqref{eq:preliminary-local-approximation},
\[
 \ip{\varepsilon r}{Z_i^a}=0,\qquad
 \norm r_{L^p}\le C d(\varepsilon f,\Mcal_{\mathrm{HLS}}^{(\nu)})
 \le C\OmH(t).
\]
By \eqref{eq:q-comparable} and \eqref{eq:local-Sob-output},
\[
 \Qint(z,\lambda)\le C\Qint(\widehat z,\widehat\lambda)\le Ct.
\]
For $\nu=1$, $\widehat\sigma^m=\widehat{\sigma}_H$ and $\OmS(t)=t$,
so \eqref{eq:three-terms} gives
$d(\varepsilon f,\Mcal_{\mathrm{HLS}}^{(1)})\le Ct$ and hence
$\norm r_{L^p}\le Ct$.
\end{proof}

\section{Global stability in a fixed mass window}\label{sec:global-proof}

The proof of Theorem~\ref{thm:global-HLS} begins with a compactness
theorem for $f_k\ge0$ satisfying \eqref{eq:energy-window-HLS} and
$t_k\to0$. A contradiction argument  shows that
Theorem~\ref{thm:local-HLS} applies to every nonnegative function $f$
satisfying \eqref{eq:energy-window-HLS} when $t$ is sufficiently small.
For larger $t$, the upper bound in \eqref{eq:energy-window-HLS}
controls the distance.

We use the Struwe-type decomposition for nonnegative function sequences in
the form recorded in \cite[Theorem~A]{ChenKimWei}.
See also the compactness result for Palais--Smale sequences of
Palatucci and Pisante \cite{PalatucciPisante}.

\begin{theorem}\label{thm:HLS-compactness}
Let $\nu\in\N$, $0<\eta<\frac{1}{2}$, and let $(f_k)$ be a sequence
of nonnegative functions in $L^p(\R^n)$ satisfying
\begin{equation}\label{eq:HLS-compact-hyp}
 (\nu-\eta)\mathcal S_{s,n}^{\frac{n}{2s}}\le\int_{\R^n}f_k^p\dd x\le(\nu+\eta)\mathcal S_{s,n}^{\frac{n}{2s}},
 \qquad\bigl\|f_k^{\gamma}-(-\Delta)^{-s}f_k\bigr\|_{L^q}\to0.
\end{equation}
Up to a subsequence, there exist $z_{i,k}\in\R^n$ and
$\lambda_{i,k}>0$, $i=1,\ldots,\nu$, such that
\begin{equation}\label{eq:HLS-compact-concl}
 \norm{f_k-\sum_{i=1}^{\nu}U_H(z_{i,k},\lambda_{i,k})}_{L^p}\to0,
 \qquad \Qint(z_k,\lambda_k)\to0.
\end{equation}
\end{theorem}
\begin{proof}
Let $v_k=(-\Delta)^{-s}f_k$. By Proposition~\ref{prop:transfer},
$v_k\ge0$, $\GamS(v_k)\to0$, and
$\norm{v_k}_{\dot H^s}^2=\int_{\R^n}f_k^p\dd x+o(1)$.
Since $\eta<\frac{1}{2}$ and $S_{n,s}^2=\mathcal S_{s,n}$,
\cite[Theorem~A]{ChenKimWei} applies. Up to a subsequence, there
exist $U_{i,k}=U[z_{i,k},\lambda_{i,k}]$, $i=1,\ldots,\nu$.
Set $\sigma_k=\sum_{i=1}^{\nu}U_{i,k}$. Then
\[
 \norm{v_k-\sigma_k}_{\dot H^s}\to0,
 \qquad \Qint(z_k,\lambda_k)\to0.
\]

Since $f_k\ge0$ and $m\gamma=1$, we have $f_k=(f_k^\gamma)^m$.
The $L^q$ norms of $f_k^\gamma$ and $\sigma_k$ are bounded.
By \eqref{eq:bubble-duality}, \eqref{eq:power-Lp}, the Sobolev
embedding, and \eqref{eq:interaction},
\begin{align*}
    & \norm{f_k-\sum_{i=1}^{\nu}U_H(z_{i,k},\lambda_{i,k})}_{L^p}\\
    &  \qquad \qquad\le  C\left(
   \norm{f_k^\gamma-v_k}_{L^q}
   +\norm{v_k-\sigma_k}_{\dot H^s}
   +\OmH(\Qint(z_k,\lambda_k))
 \right)\to0.
\end{align*}
\end{proof}

The following proposition follows from
Theorem~\ref{thm:HLS-compactness}.

\begin{proposition}\label{prop:uniform-entrance}
Let $\nu\in\N$, $0<\eta<\frac{1}{2}$, and $\delta_4>0$.
There exists $\varepsilon_4=\varepsilon_4(n,s,\nu,\eta,\delta_4)>0$
such that, if $f\in L^p(\R^n)$ is nonnegative function
and satisfies
\begin{equation}\label{eq:entrance-window}
 (\nu-\eta)\mathcal S_{s,n}^{\frac{n}{2s}}\le\int_{\R^n}f^p\dd x\le(\nu+\eta)\mathcal S_{s,n}^{\frac{n}{2s}},\qquad t\le\varepsilon_4,
\end{equation}
then there exist $z_i\in\R^n$ and $\lambda_i>0$,
$i=1,\ldots,\nu$, such that
\begin{equation}\label{eq:uniform-entrance-conclusion}
 \norm{f-\sum_{i=1}^{\nu}U_H(z_i,\lambda_i)}_{L^p}\le\delta_4,
 \qquad \Qint(z,\lambda)\le\delta_4.
\end{equation}
\end{proposition}
\begin{proof}
Suppose the proposition is false. For each $k$, choose a
nonnegative function $f_k\in L^p(\R^n)$ satisfying the integral inequalities
in \eqref{eq:entrance-window} and
\[
 \norm{f_k^\gamma-(-\Delta)^{-s}f_k}_{L^q}\le\frac{1}{k},
\]
but for every $z_i\in\R^n$ and $\lambda_i>0$, \eqref{eq:uniform-entrance-conclusion} fails.
By Theorem~\ref{thm:HLS-compactness}, up to a subsequence, there
exist $z_{i,k}\in\R^n$ and $\lambda_{i,k}>0$ such that
\[
 \norm{f_k-\sum_{i=1}^{\nu}U_H(z_{i,k},\lambda_{i,k})}_{L^p}\to0,
 \qquad \Qint(z_k,\lambda_k)\to0,
\]
a contradiction.
\end{proof}

With $\delta_4=\delta$ from Theorem~\ref{thm:local-HLS},
Proposition~\ref{prop:uniform-entrance} gives
\eqref{eq:local-neighborhood} with $\varepsilon=1$ for nonnegative $f$
satisfying \eqref{eq:energy-window-HLS} and sufficiently small $t$.
\begin{proof}[Proof of \cref{thm:global-HLS}]
Let $\delta,\varepsilon_0$ be as in \cref{thm:local-HLS}. Apply \cref{prop:uniform-entrance} with $\delta_4=\delta$ and set
\begin{equation}\label{eq:global-epsilon-choice}
 \varepsilon_5=\min\{\varepsilon_4,\varepsilon_0,1\}.
\end{equation}
If $t\le\varepsilon_5$, there are $z_i\in\R^n$ and
$\lambda_i>0$, $i=1,\ldots,\nu$, such that
$\norm{f-\sum_{i=1}^{\nu}U_H(z_i,\lambda_i)}_{L^p}\le\delta$
and $\Qint(z,\lambda)\le\delta$.
Apply \cref{thm:local-HLS} with $\varepsilon=1$ to obtain \eqref{eq:global-estimate}--\eqref{eq:global-orthogonality}.

For $t>\varepsilon_5$, take
$\nu U_H(0,1)\in\Mcal_{\mathrm{HLS}}^{(\nu)}$.
By \eqref{eq:energy-window-HLS} and
$\OmH(t)\ge\OmH(\varepsilon_5)>0$,
\[
 d(f,\Mcal_{\mathrm{HLS}}^{(\nu)})
 \le \norm{f-\nu U_H(0,1)}_{L^p}
 \le ((\nu+\eta)\mathcal S_{s,n}^{\frac{n}{2s}})^{\frac{1}{p}}
      +\nu\mathcal S_{s,n}^{\frac{n}{2sp}}
 \le C\OmH(t).
\]
\end{proof}
\appendix
\section{Two auxiliary estimates for the bubbles}\label{app:bubbles}
To estimate \eqref{eq:two-bubble}, we use a conformal change of
variables for integrals over $\{U_i\ge U_j\}$.
\begin{lemma}\label{lem:normal-form}
Let $U_i=U[z_i,\lambda_i]$ and $U_j=U[z_j,\lambda_j]$.
There exist a conformal transformation
$T:\R^n\cup\{\infty\}\to\R^n\cup\{\infty\}$ and $R\ge0$ such that,
with $J_T=|\det DT|$,
\[
 J_T^{\frac{n-2s}{2n}}U_i\circ T=U_+,
 \qquad
 J_T^{\frac{n-2s}{2n}}U_j\circ T=U_-,
\]
where
\begin{equation}\label{eq:normal-pair}
 U_\pm(x)=\alpha_{n,s}(1+|x\mp Re_1|^2)^{-\frac{n-2s}{2}}.
\end{equation}
Moreover,
\begin{equation}\label{eq:q-normal}
 q_{ij}=(2+4R^2)^{-\frac{n-2s}{2}},
 \qquad
 R=\frac{1}{2}
 \left(q_{ij}^{-\frac{2}{n-2s}}-2\right)^{\frac{1}{2}}.
\end{equation}
If $A,B\ge0$ and $A+B=\frac{2n}{n-2s}$, then
\begin{equation}\label{eq:ordered-invariance}
 \int_{\{U_i\ge U_j\}}U_i^AU_j^B\dd x
 =
 \int_{\{U_+\ge U_-\}}U_+^AU_-^B\dd x.
\end{equation}
\end{lemma}
\begin{proof}
Set $P_i=(z_i,\lambda_i^{-1})$,
$P_j=(z_j,\lambda_j^{-1})$, and
$D=d_{\mathbb H}(P_i,P_j)$. Choose $R\ge0$ by
$2+4R^2=2\cosh D$. Equation~\eqref{eq:hyperbolic-distance} gives
\[
 d_{\mathbb H}\bigl((Re_1,1),(-Re_1,1)\bigr)=D.
\]
A hyperbolic isometry maps the ordered pair
$((Re_1,1),(-Re_1,1))$ to $(P_i,P_j)$. 
The boundary map $T$ is a composition of translations, rotations,
dilations, and inversions; their weighted actions on $U[z,\lambda]$
follow by direct substitution into the bubble formula.
 For the inversion
$T(x)=\frac{x}{|x|^2}$, the action on the parameters
$(z,h)$, $h=\lambda^{-1}$, is
\[
 (z,h)\longmapsto
 \left(\frac{z}{|z|^2+h^2},\frac{h}{|z|^2+h^2}\right);
\]
the actions of translations, rotations, and dilations follow
from the formula for $U[z,\lambda]$.
Equation~\eqref{eq:hyperbolic-distance} gives
\eqref{eq:q-normal}.

The factor $J_T^{\frac{n-2s}{2n}}$ is positive, so
\[
 \{U_+\ge U_-\}
 =\{x:U_i(T(x))\ge U_j(T(x))\}.
\]
Since $A+B=\frac{2n}{n-2s}$,
\[
 U_+^A U_-^B
 =J_T\,(U_i^A U_j^B)\circ T.
\]
The change of variables $y=T(x)$ proves
\eqref{eq:ordered-invariance}.
\end{proof}

The $C^2$ bounds used in Theorem~\ref{thm:weak-strong} concern
$\sigma_H(z,\lambda)=\sum_{i=1}^{\nu}U_H(z_i,\lambda_i)$
in the coordinates \eqref{eq:coordinates}.

Fix $z\in\R^n$ and $\lambda>0$. Write
$\alpha=\frac{n+2s}{2}$,
$\lambda'=e^t\lambda$, $z'=z+\lambda^{-1}y$, and
$\xi=\lambda(x-z)$. Then
\begin{equation}\label{eq:C2-rescaled-map}
 U_H(z',\lambda')(x)=\lambda^\alpha\mathcal H(t,y;\xi),
 \qquad
 \mathcal H=c_{n,s}e^{\alpha t}A^{-\alpha},
 \quad A=1+e^{2t}|\xi-y|^2.
\end{equation}
For $|t|+|y|\le r_1$,
\[
 C^{-1}(1+|\xi|^2)\le A\le C(1+|\xi|^2),
 \qquad
 |\partial^\beta_{t,y}A|\le CA
 \quad(1\le|\beta|\le2).
\]
Differentiating $\mathcal H$ therefore yields
\begin{equation}\label{eq:C2-pointwise}
 |\partial^\beta_{t,y}\mathcal H(t,y;\xi)|
 \le C(1+|\xi|^2)^{-\alpha},
 \qquad |\beta|\le2.
\end{equation}
Since $\alpha p=n$, the right-hand side of
\eqref{eq:C2-pointwise} belongs to $L^p(\R^n)$.
Dominated convergence gives $C^2$ dependence in $L^p$.
The change of variables $\xi=\lambda(x-z)$ gives
\[
 \left\|\lambda^\alpha
 \partial^\beta_{t,y}\mathcal H
 (t,y;\lambda(\,\cdot-z))\right\|_{L^p_x}
 =
 \norm{\partial^\beta_{t,y}\mathcal H(t,y;\cdot)}_{L^p_\xi},
 \qquad |\beta|\le2.
\]
Equation~\eqref{eq:Hminus-embed} also bounds the
$\dot H^{-s}$ norms of the derivatives.
Summing over $i=1,\ldots,\nu$ proves the uniform $C^2$ bounds

\end{document}